\documentclass[12pt, reqno]{amsart}

\usepackage{amssymb, amsmath, amsthm, amsfonts, mathrsfs,enumerate}
\usepackage[colorlinks=true]{hyperref}
\usepackage[alphabetic,lite,nobysame]{amsrefs}
\usepackage{amscd}   % for commutative diagrams
\usepackage{fullpage}
\usepackage{tikz-cd} % for complicated commutative diagrams
\usepackage[all,cmtip]{xy}

\DeclareFontEncoding{OT2}{}{} % to enable usage of cyrillic fonts

\usepackage{color}
\newtheorem{lemma}{Lemma}
\newtheorem{theorem}[lemma]{Theorem}

\newtheorem{proposition}[lemma]{Proposition}
\newtheorem{prop}[lemma]{Proposition}

\newtheorem{claim*}{Claim}

\theoremstyle{definition}
\newtheorem{remark}[lemma]{Remark}

\newcommand{\A}{{\mathbb A}}

\newcommand{\PP}{{\mathbb P}}

\newcommand{\Q}{{\mathbb Q}}

\newcommand{\Z}{{\mathbb Z}}

\newcommand{\kk}{{\mathbf k}}

\newcommand{\calG}{{\mathcal G}}

\newcommand{\calQ}{{\mathcal Q}}

\usepackage[mathscr]{euscript}

\newcommand{\scrS}{{\mathscr S}}
\newcommand{\scrT}{{\mathscr T}}
\newcommand{\scrU}{{\mathscr U}}

\DeclareMathOperator{\inv}{inv}

\DeclareMathOperator{\Cor}{Cor}
\DeclareMathOperator{\Res}{Res}
\DeclareMathOperator{\Norm}{Norm}
\DeclareMathOperator{\Br}{Br}

\DeclareMathOperator{\N}{N}

\DeclareMathOperator{\Clif}{Clif}

\newcommand{\eps}{\varepsilon}

\title{Lines in pencils of quadrics with rational singular members}
\author{Brendan Creutz}
\address{School of Mathematics and Statistics, University of Canterbury, Private Bag 4800, Christchurch 8140, New Zealand}
\email{brendan.creutz@canterbury.ac.nz}
\urladdr{http://www.math.canterbury.ac.nz/\~{}b.creutz}

\author{Jacob Wilkinson}
\address{School of Mathematics and Statistics, University of Canterbury, Private Bag 4800, Christchurch 8140, New Zealand}
\email{jacob.wilkinson@pg.canterbury.ac.nz}

\begin{document}

\begin{abstract}
Let \(k\) be a global field of characteristic different from \(2\), and let \(\mathcal G\) parametrize lines on the members of a pencil of quadrics in \(\mathbb P^4_k\) with smooth base locus. We prove that if at least two singular members of the pencil are defined over \(k\), then the Brauer–Manin set of \(\mathcal G\) is nonempty. The bound is sharp: we construct a pencil over \(\mathbb Q\) with exactly one rational singular member and a Brauer–Manin obstruction to the existence of a rational line. The proof uses an involution of the parameter line to compare local evaluations of Brauer classes.
\end{abstract}
	
\maketitle

Let $k$ be a field of characteristic different from $2$. Given a pencil of quadrics in $\PP^n_k$ with smooth base locus, does some member of the pencil defined over $k$ contain a maximal linear space defined over $k$? Quertier conjectured that the answer is yes for $k=\Q$ and $n\ge 4$~\cite{Quertier}. For quadric threefolds the question asks for a line. Creutz and Viray showed that such a line always exists over a local field and, over a global field, after an extension of odd degree~\cite{CV23}. They subsequently disproved Quertier's conjecture by exhibiting a pencil over $\Q$ for which the Brauer--Manin obstruction accounts for the absence of a rational line~\cite{CV25}. Similar counterexamples over global fields of positive characteristic appear in~\cite{Fpt}. In higher dimension Quertier showed that the obstruction can already be local~\cite{Quertier2}.

In each of these counterexamples, the pencil has no rational singular member. What happens when some of its singular members are defined over the ground field? We consider pencils in $\PP^4_k$, in which case the base locus $X$ is a del Pezzo surface of degree $4$ and there are five geometric singular members in the pencil parameterized by a finite \'etale scheme $\scrS$ of degree $5$. Let $\pi\colon\calG \to \PP^1_k$ be the relative variety of lines on the quadrics in the pencil. A point of $\calG(k)$ specifies a rational member of the pencil and a $k$-line on it. Our main result is that over a global field, two rational singular members of the pencil suffice to rule out a Brauer--Manin obstruction to such a line. This bound is sharp already over $\Q$.

\begin{theorem}\label{thm:introduction}
Let $k$ be a global field of characteristic different from $2$, and consider a pencil of quadrics in $\PP^4_k$ with smooth base locus. If at least two singular members of the pencil are defined over $k$, then $\calG(\A_k)^{\Br(\calG)}\ne\emptyset$. For each $r\in\{0,1\}$ there is a pencil over $\Q$ with exactly $r$ rational singular members and $\calG(\A_\Q)^{\Br(\calG)}=\emptyset$.
\end{theorem}

\begin{remark}\label{remI4}
	The hypothesis that $k$ is a global field here is essential, since over general fields all five singular members can be rational while $\calG$ has no rational points~\cite[Section~7C]{CV23}. In these examples, the index of the base locus $X$ is $4$.
\end{remark}

Every nonconstant Brauer class on $\calG$ arises from a degree $2$ subscheme of $\scrS$, and if every such class has a reducible representative, then the Brauer set is nonempty~\cite[Corollaries~5.2 and~6.1 and Remark~6.2]{CV23}. An obstruction therefore requires a closed point of degree $2$ in $\scrS$, leaving only the splitting types $(2,3)$, $(2,2,1)$, and $(2,1,1,1)$. To prove the theorem, we eliminate the last type by using an involution of the pencil allowing us to compare local Brauer class evaluations (see Proposition~\ref{prop1} and Theorem~\ref{thm1}). Examples of type $(2,3)$ with a Brauer--Manin obstruction appear in~\cite{CV25}. We use similar methods to produce an example of type $(2,2,1)$ in Section~\ref{sec:221}.

\subsection*{Consequences for $k$-lines and quadratic points over global fields}
A general line on a member of the pencil cuts out a degree $2$ subscheme of $X$, and conversely any two general points of $X$ span a line on a unique member of the pencil. This gives a birational correspondence between $\calG$ and $\operatorname{Sym}^2 X$~\cite[Proposition~4.4]{CV23}. In particular, $\calG(k)\ne\emptyset$ precisely when $X$ has a point over an extension of $k$ of degree at most two.

Over a global field one expects $\calG(k)$ to be dense in its Brauer set, as predicted over number fields by Colliot-Thélène's conjecture for rationally connected varieties~\cite[p.~174]{CT03}. Indeed, the generic fiber of $\pi$ is a Severi--Brauer threefold, so $\calG$ is rationally connected. Together with Theorem~\ref{thm:introduction}, this expectation predicts a $k$-line on a member of the pencil whenever at least two singular members are $k$-rational.

Over a number field, the existence of such a line follows under Schinzel's hypothesis from a theorem of Serre on pencils of Severi--Brauer varieties, proved in greater generality by Colliot-Thélène and Swinnerton-Dyer~\cite[Theorem~4.2]{CTSD94}. When all five singular members are rational, the existence of a line follows unconditionally from Harpaz, Skorobogatov and Wittenberg over $\Q$~\cite[Corollary~3.4]{HSW14} and from Kai over an arbitrary number field~\cite[Theorem~13.4]{Kai}. For splitting type $(2,1,1,1)$ over $\Q$, Theorem~\ref{thm:introduction} and the result of Achenjang and Woo~\cite[Corollary~9.4]{AW26} give the same conclusion when the degree $2$ point of $\scrS$ has imaginary quadratic residue field.

Over a global function field $k$ of odd characteristic, two rational singular members suffice unconditionally for the existence of a $k$-line on a member of the pencil. If the Brauer set of $\calG$ is nonempty, there is a quadratic extension $K/k$ with $X_K(\A_K)^{\Br(X_K)}\ne\emptyset$~\cite[Proposition~3.6(4) and proof of Theorem~1.2(5)]{CV23}. Tian's theorem~\cite[Theorem~1.5]{Tian} gives $X(K)\ne\emptyset$ and hence a $k$-line on a member of the pencil. We note that for global fields of characteristic $2$, $\calG(k)$ is always nonempty by \cite[Proposition 2.11]{CV23}.

A recent result of Colliot-Thélène and Scavia~\cite[Theorem~1.2]{CTS26} combined with~\cite[Theorem 1.1]{CV23} shows that, over number fields, $\calG(k)$ is nonempty when $X$ has Picard rank at least $2$. In terms of the pencil, $X$ has Picard rank at least $2$ precisely when some singular quadric has square discriminant over its field of definition~\cite[Proposition~2.3]{VAV14}. This condition is independent of the number of rational singular fibers, and so does not give a result for the Picard rank $1$ surfaces covered by Theorem~\ref{thm:introduction}. Our theorem, however, gives only a nonempty Brauer set rather than a $k$-point on $\calG$. We obtain this by using the rational singular fibers to control the local evaluation maps of a Brauer class. It is reasonable to ask if over a number field one can one use two rational singular members to construct a point of degree at most two on $X$ directly. As noted in Remark~\ref{remI4}, some arithmetic input or hypothesis on the index of $X$ would be required.

\subsection*{Acknowledgements}
Both authors were supported by the Marsden Fund administered by Royal Society | Te Ap\={a}rangi. The example in Section~\ref{sec:221} is taken from the second authors MSc Thesis at the University of Canterbury \cite{Wilkinson}. The first author would like to thank Bianca Viray for helpful discussions.

\subsection*{Use of AI}
Some of the results here are based on the MSc thesis of the second author \cite{Wilkinson} which was completed without the assistance of AI. This included the example in Section~\ref{sec:221} as well as the collection of experimental data using Magma~\cite{BCP} which suggested Proposition~\ref{prop3}. A proof of that proposition was subsequently obtained with support from GPT-5.6 Sol which included assistance writing Magma code used to collect and interpret further experimental data, and to formulate conjectures that were subsequently refined and proved through an extended dialogue. One of the key ideas in the proof (the use of the involution in Section 2) was suggested by ChatGPT. The authors
take full responsibility for the mathematical content of the paper.

\section{Notation}
Throughout, $k$ has characteristic different from $2$, and $k^s$ denotes a separable closure. We write $\PP^1$ for $\PP^1_k$. We retain $X$, $\scrS$ and $\pi\colon\calG\to\PP^1$ from the introduction. Write $\calQ\to\PP^1$ for the pencil and $Q_t$ for its fiber over $t$, so that $\calG_t$ parametrizes lines on $Q_t$. For a closed point $s\in\scrS$, let $\kk(s)$ be its residue field and let $\eps_s\in\kk(s)^\times/\kk(s)^{\times2}$ be the discriminant of the nondegenerate rank-four form obtained by quotienting by the radical of $Q_s$.

In computations with an affine coordinate $z$, we choose $\infty$ outside $\scrS$. For a nonempty subscheme $\scrU\subseteq\scrS$, write $\kk(\scrU)=\prod_{s\in\scrU}\kk(s)$ for its coordinate algebra, $\theta_\scrU$ for the image of $z$ in this algebra, and $f_\scrU(z)$ for the monic polynomial cutting out $\scrU$. Put $\eps_\scrU=(\eps_s)_{s\in\scrU}$. We use the same notation for square classes and their representatives. Norms and corestrictions from a product of fields are the product of the norms and the sum of the corestrictions, respectively. We abbreviate $\N_{\kk(\scrU)/k}$ to $\N$ when its source is clear.

Write $(a,b)$ for the Brauer class of a quaternion algebra. Following~\cite{CV23}, put
\begin{equation}\label{eq:gammaU}
  \gamma_\scrU=\Cor_{\kk(\scrU)/k}(\eps_\scrU,z-\theta_\scrU)
  \quad\text{in }\Br(k(z))[2],
\end{equation}
where corestriction is taken after adjoining $z$. If $\N(\eps_\scrU)$ is a square, this class is unramified at $\infty$ with $\gamma_\scrU(\infty)=0$, and its pullback $\pi^*\gamma_\scrU$ extends to a class $\beta_\scrU\in\Br(\calG)[2]$ by~\cite[Proposition~5.1]{CV23}. For $y\in\calG$ above $t$ outside $\scrU$, evaluation of $\beta_\scrU$ at $y$ is the restriction of $\gamma_\scrU(t)$ to $\kk(y)$. For $\scrT\subseteq\scrS$ disjoint from $\scrU$, write $\gamma_\scrU(\scrT)\in\Br(\kk(\scrT))$ for the tuple of evaluations at the closed points of $\scrT$. When $\scrT$ has degree two and $\N(\eps_\scrT)$ is a square, its discriminant class descends to $k$. In quaternion symbols over $k$ or $k(z)$ involving $\eps_\scrT$, we use a representative of such a descent.

\section{Involution from a pair of degree $2$ subschemes}\label{sec:involution}
In this section we assume $\scrT,\scrU\subset \scrS$ are disjoint degree $2$ subschemes and that $\N(\eps_\scrT) \in k^{\times 2}$. Over the separable closure $k^s$ of $k$ write
\[
  \scrT(k^s)=\{\theta,\theta'\},\qquad \scrU(k^s)=\{\phi,\phi'\}.
\]
There is a unique involution $\iota=\iota_{\scrT,\scrU} : \PP^1 \to \PP^1$ which exchanges $\theta$ with $\theta'$ and $\phi$ with $\phi'$.  This involution is defined over $k$, since the indicated permutation of the four geometric points is Galois invariant. The two fixed points of this involution determine a quadratic \'etale algebra over $k$. The reader may verify that the square class of this quadratic algebra is equal to the square class of the resultant
\[
	\N_{\kk(\scrT)/k}(f_\scrU(\theta)) = \Res(f_\scrT,f_\scrU) = \Res(f_\scrU,f_\scrT) = \N_{\kk(\scrU)/k}(f_\scrT(\phi))
\]	
of the degree $2$ polynomials $f_\scrT(z) = (z-\theta)(z-\theta')$ and $f_\scrU(z) = (z-\phi)(z-\phi')$.

%The following lemma relates this to the resultant
%\[
%	\N_{\kk(\scrT)/k}(f_\scrU(\theta)) = \operatorname{Res}(f_\scrT,f_\scrU) = \Res(f_\scrU,f_\scrT) = \N_{\kk(\scrU)/k}(f_\scrT(\phi))
%\]	
%of the degree $2$ polynomials $f_\scrT(z) = (z-\theta)(z-\theta')$ and $f_\scrU(z) = (z-\phi)(z-\phi')$.
%
%\begin{lemma}\label{lem:fixed-point-resultant}
%The square class of the quadratic \'etale algebra corresponding to the fixed-point
%subscheme of $\iota$ is $\Res(f_\scrT,f_\scrU)\in k^\times/k^{\times 2}.$
%\end{lemma}
%
%\begin{proof}
%
%Write
%\[
%  f_\scrT(z)=z^2-s_\scrT z+p_\scrT,
%  \qquad
%  f_\scrU(z)=z^2-s_\scrU z+p_\scrU,
%\]
%and
%\[
%  \iota(z)=\frac{Az+B}{Cz-A}.
%\]
%The condition that $\iota$ exchanges the two roots of $f_\scrT$ and the two
%roots of $f_\scrU$ gives
%\[
%  As_\scrT +B-Cp_\scrT =0,
%  \qquad
%  As_\scrU +B-Cp_\scrU =0.
%\]
%Thus, up to multiplication of $A,B,C$ by a common scalar, we may take
%\[
%  A=p_\scrT -p_\scrU ,
%  \qquad
%  B=s_\scrT p_\scrU -s_\scrU p_\scrT ,
%  \qquad
%  C=s_\scrT -s_\scrU .
%\]
%
%The fixed points of $\iota$ satisfy
%\[
%  z=\frac{Az+B}{Cz-A},
%\]
%or equivalently
%\[
%  Cz^2-2Az-B=0.
%\]
%The discriminant of this quadratic polynomial is
%\[
%  4(A^2+BC).
%\]
%Hence the quadratic \'etale algebra of fixed points has squareclass
%$A^2+BC$.
%
%On the other hand, the standard formula for the resultant of the two
%monic quadratics gives
%\[
%  \Res(f_\scrT ,f_\scrU )
%  =
%  (p_\scrT -p_\scrU )^2
%  +(s_\scrT -s_\scrU )(s_\scrT p_\scrU -s_\scrU p_\scrT )
%  =
%  A^2+BC.
%\]
%The result follows.
%\end{proof}

We now examine how the evaluation map for $\gamma_\scrT$ changes under this involution.

\begin{proposition}\label{prop1}
	For any $t \in \PP^1(k)$ outside of $\scrT$ we have $\gamma_\scrT(\iota(t)) = \gamma_\scrT(t) + \Cor_{\kk(\scrU)/k}(\gamma_\scrT(\scrU))$. 
\end{proposition}	
	
\begin{proof}
Since $\iota$ preserves $\scrT$, the divisor of $f_\scrT(\iota(z))/f_\scrT(z)$ is $2(\infty-\iota(\infty))$. Write the quotient as $cg(z)^2$ with $c\in k^\times$ and $g\in k(z)$. If $\iota$ fixes $\infty$, it is affine and swaps the roots, so the quotient is $1$ and both fixed points are rational. Otherwise $g$ has degree one, and at either fixed point $\alpha$ we have $cg(\alpha)^2=1$, so $k(\alpha)=k(g(\alpha))=k(\sqrt c)$. In either case $c$ represents the square class of the fixed-point algebra, namely $\Res(f_\scrT,f_\scrU)$ as observed above. Thus
	\[
		\gamma_\scrT(\iota(t)) - \gamma_\scrT(t) = (\eps_\scrT,c) = (\eps_\scrT,N_{\kk(\scrU)/k}(f_\scrT(\phi))) = \Cor_{\kk(\scrU)/k}(\gamma_\scrT(\scrU))\,.
	\]
\end{proof}

We also obtain a result comparing the classes of the fibers $\calG_t$ and $\calG_{\iota(t)}$ in $\Br(k)$.

\begin{lemma}\label{lem2}
	Assume $N(\eps_\scrU) \in k^{\times 2}$. For any $t \in \PP^1(k)$ outside $\scrS\cup\iota(\scrS)$ we have 
	\[
		[\calG_{\iota(t)}] = [\calG_t]  +\Cor_{\kk(\scrU)/k}(\gamma_\scrT(\scrU)) + \Cor_{\kk(\scrT)/k}(\gamma_\scrU(\scrT))\,.
	\]
\end{lemma}

\begin{proof}
	Write $\scrS = \scrT \cup \scrU \cup \{ v \}$. Since $N(\eps_\scrS)$ is a square, the hypothesis gives $N(\eps_v) \in k^{\times 2}$ and so $\gamma_\scrU = \gamma_{\scrS-\scrT}$. From the proof of \cite[Proposition 5.1]{CV23} we have $[\calG_\eta] + [\calG_\infty] = \gamma_\scrS = \gamma_{\scrT} + \gamma_\scrU$ in $\Br(\kk(\PP^1))$, where $\calG_\eta$ is the generic fiber of $\calG \to \PP^1$. Evaluating this expression at $\iota(t)$ and at $t$ and subtracting gives
	\[
		[\calG_{\iota(t)}] - [\calG_t] = \left(\gamma_\scrT(\iota(t)) - \gamma_\scrT(t)\right) + \left(\gamma_\scrU(\iota(t)) - \gamma_\scrU(t)\right)\,.
	\]
	Under the hypothesis $N(\eps_\scrU) \in k^{\times 2}$, the roles of $\scrT$ and $\scrU$ in Proposition~\ref{prop1} are interchangeable. This allows us to compute both grouped terms in the expression above to obtain the result.
\end{proof}

\section{The Clifford classes $C_\scrT$ and $C_\scrT'$}

In this section $\scrT$ is a degree $2$ subscheme of $\scrS$ such that $N(\eps_\scrT) \in k^{\times 2}$. The Clifford class 
\begin{equation}\label{eq:CU}
  C_\scrT:=\Cor_{\kk(\scrT)/k}\bigl(\Clif(Q_\scrT)\bigr)\in\Br(k),
\end{equation}
of \cite[Definition~5.7]{CV23} and the modified class 
\begin{equation}\label{eq:CU'}
  C_\scrT':=C_\scrT + (\eps_\scrT,-\Delta_\scrT \N(Q_\infty(v_\scrT))) \in \Br(k)
\end{equation}
introduced in \cite[Lemma 5.14 and Section 7A]{CV23} play a prominent role in the study of the evaluation map $\beta_\scrT : \calG(k) \to \Br(k)$. Here $v_\scrT$ is the vertex of $Q_\scrT$ and $\Delta_\scrT$ is the discriminant of $\kk(\scrT)$. In this section we reinterpret $C_\scrT$ and $C_\scrT'$ as classes obtained by evaluating $\gamma_\scrT$ and $\gamma_{\scrS - \scrT}$ at subschemes of $\scrS$. Specifically we have the following.

\begin{prop}\label{prop:CT}
	Suppose $k$ is a local field and $\scrT \subset \scrS$ is a degree $2$ subscheme such that $N(\eps_\scrT) \in k^{\times 2}$ and $\eps_\scrT \not\in \kk(\scrT)^{\times 2}$. Then
	\begin{enumerate}
		\item\label{it:prop1} $C_\scrT'=  \Cor_{\kk(\scrT)/k}(\gamma_{\scrS-\scrT}(\scrT))$\,, and
		\item\label{it:prop2} $C_\scrT = \Cor_{\kk(\scrT)/k}(\gamma_{\scrS-\scrT}(\scrT)) + \Cor_{\kk(\scrS-\scrT)/k}\gamma_\scrT(\scrS-\scrT)$.
	\end{enumerate}
\end{prop}

\begin{proof}
	By \cite[Lemma 5.14]{CV23} there is a $y \in \calG(\kk(\scrT))$ above the tautological point of $\scrT$ with $\Cor_{\kk(\scrT)/k}\beta_\scrT(y) = C_\scrT'$. Since $\beta_\scrT + \beta_{\scrS - \scrT} = [\calG_\infty]$ and $\Cor_{\kk(\scrT)/k}([\calG_\infty]) = 2[\calG_\infty] = 0$, we get 
\[
	C_\scrT' = \Cor_{\kk(\scrT)/k}(\beta_{\scrS - \scrT}(y)) = \Cor_{\kk(\scrT)/k}(\gamma_{\scrS-\scrT}(\pi(y))) = \Cor_{\kk(\scrT)/k}(\gamma_{\scrS-\scrT}(\scrT))\,.
\]
This gives~\eqref{it:prop1}. To prove~\eqref{it:prop2}, it suffices to show that \[\Cor_{\kk(\scrS-\scrT)/k}\gamma_\scrT(\scrS-\scrT) = (\eps_\scrT,-\Delta_\scrT \N(Q_\infty(v_\scrT)))\,.\]

Using $f_\scrS=f_\scrT f_{\scrS-\scrT}$, let $M_0,M_\infty$ be symmetric matrices corresponding to the quadratic forms $Q_0$ and $Q_\infty$. Then \[ \det(M_0 + zM_\infty) = cf_\scrS(z)\] for some constant $c \in k^\times$. If $s \in \scrS(k^s)$ is a root of $f_\scrS$, then $M_s = M_0 + sM_\infty$ has rank $4$, with kernel spanned by the vertex $v_s$ of the singular quadric $\mathcal{Q}_s$. Choose a basis over $k(s)$ with first vector $v_s$. In this basis $M_s=0\oplus B$, where $\det B$ represents $\eps_s$. Jacobi's formula gives the derivative of the determinant at $s$ in this basis as $\det(B)Q_\infty(v_s)$. Since the change of basis multiplies the determinant by a square, we obtain
\[
  cf_\scrS'(s)\equiv \eps_s Q_\infty(v_s) \pmod{k(s)^{\times 2}}.
\]

For $\theta$ the tautological point of $\scrT$, we get $\eps_\theta Q_\infty(v_\theta) \equiv cf'_\scrT(\theta)f_{\scrS-\scrT}(\theta)$. Taking norms using that $\N_{\kk(\scrT)/k}(c), \N_{\kk(\scrT)/k}(\eps_\theta) \in k^{\times 2}$ and that $\N_{\kk(\scrT)/k}(f'_\scrT(\theta)) \equiv -\Delta_\scrT$ we obtain \[
 \N_{\kk(\scrT)/k}(Q_\infty(v_\theta)) \equiv -\Delta_\scrT  \N_{\kk(\scrT)/k}(f_{\scrS-\scrT}(\theta))\,\quad\text{modulo squares.}\]
 For the tautological points $\theta$ of $\scrT$ and $\phi$ of $\scrS-\scrT$ we have
\[
	\N_{\kk(\scrT)/k}(f_{\scrS-\scrT}(\theta)) = \Res(f_\scrT,f_{\scrS-\scrT}) = \Res(f_{\scrS-\scrT},f_\scrT) = \N_{\kk(\scrS-\scrT)/k}(f_\scrT(\phi))\,,
\]
where we have used that the two resultants are equal because $\deg(f_\scrT)\deg(f_{\scrS-\scrT}) = 2\cdot 3$ is even. So $\N_{\kk(\scrT)/k}(Q_\infty(v_\theta)) \equiv -\Delta_\scrT\N_{\kk(\scrS-\scrT)/k}(f_\scrT(\phi))$ modulo squares. Multiplying both sides by $-\Delta_\scrT$ and pairing with $\eps_\scrT$ we obtain
 \[(\eps_\scrT,-\Delta_\scrT\N_{\kk(\scrT)/k}(Q_\infty(v_\scrT))) = (\eps_\scrT,\N_{\kk(\scrS-\scrT)/k}(f_\scrT(\phi))) = \Cor_{\kk(\scrS-\scrT)/k}\gamma_\scrT(\scrS-\scrT)\,. \]
\end{proof}

\section{A local nonconstant evaluation result}

In this section we will prove the following result giving nonconstancy of the evaluation map $\beta_\scrT : \calG(k) \to \Br(k)$.

\begin{proposition}\label{prop3}
	Suppose $k$ is a local field of characteristic not equal to $2$, $\scrT \subset \scrS$ is a degree $2$ subscheme with $\N(\eps_\scrT) \in k^{\times 2}$, 
	and $\scrS$ splits as $\scrT \cup \{ u_1,u_2,u_3 \}$ with $u_i \in \PP^1(k)$. If $\eps_\scrT \not\in \kk(\scrT)^{\times 2}$ and $\Cor_{\kk(\scrT)/k}(\gamma_{\scrS-\scrT}(\scrT)) \ne 0$, then $\beta_\scrT : \calG(k) \to \Br(k)$ is nonconstant.
\end{proposition}

For the proof, we require the following lemma from~\cite{CV23}.

\begin{lemma}\label{lem:Gu}
	Suppose $k$ is a local field, $u \in (\scrS-\scrT)(k)$ and $\eps_u \not\in k^{\times 2}$. Then there exists $y \in \calG_u(k)$ with $\beta_\scrT(y) = \gamma_\scrT(u)$.
\end{lemma}

\begin{proof}
	Over a local field every nondegenerate rank $4$ quadratic form of nonsquare discriminant is isotropic. So the rank $4$ quadric in the pencil above $u$ contains a smooth $k$-point. Since it is a cone over its singular point it also contains the line through this smooth point and its vertex. The fiber $\calG_u$ parameterizes lines on this quadric, so $\calG_u(k) \ne \emptyset$. By pullback, $\beta_\scrT(y) = \gamma_\scrT(\pi(y)) = \gamma_\scrT(u)$ for all $y \in \calG_u(k)$.
\end{proof}

\begin{proof}[Proof of Proposition~\ref{prop3}]
	Suppose $\scrT(k^s) = \{ \theta,\theta'\}$ and let $\eps_i \in k^\times$ be the discriminant of the rank $4$ quadric at $u_i$, for $i \in \{1,2,3\}$. We compute
	\begin{align*}
		D_\scrT &:= \Cor_{\kk(\scrT)/k}(\gamma_{\scrS-\scrT}(\scrT)) = \sum_{i = 1}^3\Cor_{\kk(\scrT)/k}(\eps_i,\theta-u_i) = \sum(\eps_i,f_\scrT(u_i))\,,\text{ and}\\
		D_{\scrS-\scrT} &:= \Cor_{\kk(\scrS-\scrT)/k}(\gamma_\scrT(\scrS-\scrT)) = \sum_{i = 1}^3 \gamma_\scrT(u_i)\,,
	\end{align*}
	and note that the hypothesis assumes $D_\scrT$ is nonzero.
	
	If $\eps_i \not\in k^{\times 2}$ for all $i \in \{ 1,2,3\}$, then there are points $y_1,y_2,y_3 \in \calG(k)$ with $\beta_\scrT(y_i) = \gamma_\scrT(u_i)$ by Lemma~\ref{lem:Gu}. By \cite[Lemma 5.11]{CV23} there is also a point $y_0 \in \calG(k)$ with $\beta_\scrT(y_0) = C_\scrT$. From the computation of $D_{\scrS-\scrT}$ above and Proposition~\ref{prop:CT}\eqref{it:prop2} we get
	\[
		\sum_{i=0}^3 \beta_\scrT(y_i) = C_\scrT + \sum_{i=1}^3 \gamma_\scrT(u_i) = C_\scrT + D_{\scrS-\scrT} = D_\scrT\,.
	\]
	Since $\beta_\scrT$ is $2$-torsion and $D_\scrT \ne 0$, the $\beta_\scrT(y_i)$ cannot all be equal. Thus $\beta_\scrT$ is nonconstant when all of the $\eps_i$ are nonsquares.
	
	Now assume some $\eps_i$ is a square. Relabelling if needed we can assume $\eps_3$ is a square. Set $\scrU = \{u_1,u_2\}$. Since $\N(\eps_\scrS)$ and $\N(\eps_\scrT)$ are both squares, $\eps_1\eps_2 = \N(\eps_\scrU)$ is also a square. However, $\eps_1$ and $\eps_2$ are not themselves squares, because $D_\scrT \ne 0$. So, by Lemma~\ref{lem:Gu} we obtain the existence of $y_i \in \calG_{u_i}(k)$ for $i = 1,2$ which have $\beta_\scrT(y_i) = \gamma_\scrT(u_i)$.
	
	As in Section~\ref{sec:involution}, the pair $\scrT,\scrU$ determines an involution $\iota : \PP^1 \to \PP^1$ which swaps $u_1$ with $u_2$ and swaps the roots $\theta$ and $\theta'$ of $f_\scrT(z)$. Proposition~\ref{prop1} gives
	\[
		\beta_\scrT(y_1) - \beta_\scrT(y_2) = \gamma_\scrT(u_1) - \gamma_\scrT(u_2) = \Cor_{\kk(\scrU)/k}(\gamma_\scrT(\scrU))\,.
	\]
	If $\Cor_{\kk(\scrU)/k}(\gamma_\scrT(\scrU)) \ne 0$, this shows that $\beta_\scrT$ is nonconstant. Hence we assume $\Cor_{\kk(\scrU)/k}(\gamma_\scrT(\scrU)) = 0$.	
	For $t\in W(k)$, where $W=\PP^1\setminus(\scrS\cup\iota(\scrS))$, Lemma~\ref{lem2} gives
	\[
		[\calG_{\iota(t)}] = [\calG_t] + \Cor_{\kk(\scrT)/k}(\gamma_{\scrU}(\scrT)) = [\calG_t] + D_\scrT\,,
	\]
	where we have used that $\eps_3$ is a square to get $\Cor_{\kk(\scrT)/k}(\gamma_{\scrU}(\scrT)) = D_\scrT$. Since $D_\scrT \ne 0$ and $\Br(k)[2]$ is cyclic, this says that exactly one of $\calG_{t}(k)$ and $\calG_{\iota(t)}(k)$ is nonempty. Since $\Cor_{\kk(\scrU)/k}(\gamma_\scrT(\scrU)) = 0$, Proposition~\ref{prop1} gives $\gamma_\scrT(\iota(t)) = \gamma_\scrT(t)$. Thus every value of $\gamma_\scrT$ on $W(k)$ occurs as a value of $\beta_\scrT$ on $\calG(k)$.

Put $L=\kk(\scrT)$ and let $\eps\in k^\times$ represent the descent of $\eps_\scrT$. Since $\eps$ is nonsquare in $L$, nondegeneracy of the local Hilbert pairing and the projection formula give an $x\in L^\times$ with $(\eps,\N(x))\ne 0$ (using the pairing on each factor if $L$ is split). The norm of a scalar is a square, so $x=b(t-\theta)$ for some $b\in k^\times$ and $t\in k$, where $\theta$ is the tautological element of $L$. Hence $\gamma_\scrT(t)=(\eps,f_\scrT(t))=(\eps,\N(x))\ne 0$, whereas $\gamma_\scrT(\infty)=0$. By local constancy both values occur on $W(k)$, proving the proposition.
\end{proof}
	
	\section{Pencils with at least two rational singular members}\label{sec:2111}

	We now prove the first statement of Theorem~\ref{thm:introduction}.
	
	\begin{theorem}\label{thm1}
Let $k$ be a global field of characteristic different from $2$. If $|\scrS(k)|\ge 2$, then $\calG(\A_k)^{\Br(\calG)}\ne\emptyset$.
\end{theorem}

\begin{proof}
We may assume that neither condition of~\cite[Corollary~6.1]{CV23} holds, since otherwise the Brauer set is nonempty. Then~\cite[Remark~6.2]{CV23} shows that $\Br(\calG)/\Br_0(\calG)$ has order $2$ and is generated by $\beta_\scrT$ for a closed point $\scrT\subset\scrS$ of degree two with $\N(\eps_\scrT)\in k^{\times 2}$. The complement $\scrS-\scrT$ has degree three and contains at least two $k$-points, so it consists of three $k$-points.

By~\cite[Section~7A]{CV23} there is a place $v$ where $\eps_\scrT$ is nonsquare in $\kk(\scrT_v)$ and $C'_\scrT$ has nonzero invariant. By Proposition~\ref{prop:CT}\eqref{it:prop1}, the hypotheses of Proposition~\ref{prop3} therefore hold over $k_v$, so $\inv_v\circ\beta_\scrT$ takes both values $0$ and $1/2$. Starting with an adelic point of $\calG$, which exists by~\cite[Corollary~4.6]{CV23}, we may thus choose its $v$-component so that the sum of the local invariants of $\beta_\scrT$ is zero. This gives an adelic point orthogonal to $\Br(\calG)$.
\end{proof}

\section{The case of one rational singular quadric}\label{sec:221}

In this section we will present the example of a pencil of quadrics over $\mathbb{Q}$ with a rational singular quadric which has a Brauer-Manin obstruction to rational lines which appeared in \cite{Wilkinson}.

The discussion following Theorem~\ref{thm:introduction} shows that $\scrS$ must have splitting type $(2,2,1)$. Define
\[
	f_\scrT(z) = z^2+\frac{z}{2}-\frac{1}{4}\,, \qquad \text{and} \qquad
	f_\scrU(z) = z^2+2z+5\,.
\]
Let $\scrS \subset \A^1_\Q$ be the subscheme defined by the vanishing of the separable degree $5$ polynomial $f_\scrS = zf_\scrT f_\scrU$ and let $\eps_\scrT=-3$, $\eps_\scrU=7\theta_\scrU$, and $\eps_0=5$. 

Then $N(\eps_\scrS) = 105^2 \in \Q^{\times 2}$, so described in~\cite{Flynn} (see also \cite[Proposition 4.4]{CV23}), the pair $\left(\scrS,\eps_\scrS\right)$ determines a pencil of quadrics. The pencil can be computed using the method described in~\cite[Section 5]{BBFL} and in block diagonal form as described in~\cite[Section 2.3]{CV25}. This results in the pencil of quadrics $\mathcal{Q} \to \PP^1$ defined by the vanishing of $Q_z := Q_0 + z Q_\infty$ where 
\begin{align*}
Q_0 &=6u_1^2-42u_1u_2+12u_2^2-49u_3^2+56u_3u_4+189u_4^2\,,\\
Q_\infty &=123u_0^2+72u_1^2-12u_1u_2+21u_2^2-14u_3^2+98u_3u_4-28u_4^2.
\end{align*}
Note that $Q_0$ has rank $4$, so $\mathcal{Q}_0$ is a rational singular quadric in the pencil.

\begin{theorem}\label{thm:221}
	For the pencil above, $\calG(\A_\Q)^{\Br}= \emptyset$.
\end{theorem}

We recall some notation needed for the proof.
Following Equation~$\eqref{eq:gammaU}$, we have the following elements of $\Br\left(\kk\left(\PP^1\right)\right)$
\begin{gather*}
\gamma_\scrT=\Cor_{\Q\left(\scrT\right)/\Q}\left(-3, z-\theta_\scrT\right)=\left(-3,z^2+\frac{z}{2}-\frac{1}{4}\right)\\
\gamma_{\scrS-\scrT}=\gamma_{\scrU}+\gamma_0=\Cor_{\Q\left(\scrU\right)/\Q}\left(7\theta_\scrU, z-\theta_\scrU\right)+\left(5,z\right).
\end{gather*}
Since $\eps_\scrT$ and $\eps_{\scrS - \scrT}$ have square norm, the pullbacks $\beta_{\scrT}=\pi^*\gamma_{\scrT}$ and $\beta_{\scrS-\scrT}=\pi^*\gamma_{\scrS-\scrT}$ give classes in $\Br(\calG)$. Since the only degree $2$ subscheme, $\scrT'$, of $\scrS$ with $\Norm_{\Q\left(\scrT'\right)/\Q}\eps_{\scrT'}\in\Q^{\times 2}$ is $\scrT$, the Brauer group modulo constant algebras ($\Br\calG/\Br_0\calG$) is generated by the $2$-torsion element $\beta_\scrT$ by \cite[Corollary 5.2]{CV23}. The map $\inv_p\circ \beta_\scrT : \calG(\Q_p) \to \Q/\Z$ is given by 
\[
y \mapsto \begin{cases} 
	\inv_p(\gamma_\scrT(\pi(y))) &\text{if $\pi(y) \not\in \scrT(\Q_p)$,}\\ 
	\inv_p(\gamma_{\scrS-\scrT}(\pi(y)) + [G_\infty]) &\text{if $\pi(y) \not\in (\scrS-\scrT)(\Q_p)$\,.} \end{cases}
\]
and one can check that 
\begin{equation}\label{eq:Ginfty}
	\inv_p([\calG_\infty]) = \begin{cases} 1/2 & \text{if $p \in \{\infty,3,7,41\}$,}\\ 0 & \text{otherwise.}\end{cases}
\end{equation}

\begin{lemma}\label{lem:not35}
For $p\notin\{3,5\}$ the evaluation map
$\inv_p\circ\beta_\scrT\colon\calG(\Q_p)\to\Q/\Z$
is constant, with value $1/2$ if $p\in\{\infty,41\}$
and $0$ otherwise.
\end{lemma}

\begin{proof}
	For $p \in \{2,7\}$ we have $\eps_{\scrT} \in \kk(\scrT_{\Q_p})^{\times 2}$, so $\beta_\scrT \otimes \Q_p$ is trivial. For $p \in \{ \infty, 41\}$ we have similarly that $\eps_{\scrS-\scrT}$ is a square over $\Q_p$, in which case $\beta_{\scrS-\scrT} = 0$. So $\beta_\scrT = \beta_{\scrS-\scrT} + [G_\infty] = [G_\infty]$. Then it follows from \eqref{eq:Ginfty} that $\beta_\scrT$ takes the constant value $\inv_p([G_\infty]) = 1/2$.
	
	Now suppose $p \not\in \{ \infty,2,3,5,7,41\}$. Then $\scrT$ and $\scrS-\scrT$ have disjoint reductions mod $p$ and the discriminants $\eps_\scrT$ and $\eps_{\scrS-\scrT}$ have valuations $0$. Let $t \in \PP^1(\Q_p) - \scrT(\Q_p)$. If $\nu_p(t) < 0$, then $f_\scrT(t)$ has even valuation and so $\gamma_\scrT(t) = (-3,f_\scrT(t)) = 0$. If $\nu_p(t) \ge 0$ and $f_\scrT(t)$ is a unit, then the same conclusion holds. In the remaining case, $\nu_p(t) \ge 0$ and $f_\scrT(t)$ vanishes mod $p$. Since $\scrT$ and $\scrS-\scrT$ have disjoint reductions mod $p$, we have $f_{\scrS-\scrT}(t)$ is a unit and so $\gamma_{\scrS-\scrT}(t) = 0$. Hence $\beta_\scrT(t) = \inv_p(\gamma_{\scrS-\scrT}(t) + [\mathcal{G}_\infty]) = 0 + 0 = 0$.\end{proof}

\begin{remark}
In general, given a pencil of quadrics in $\PP^4$ and a class $\beta_\scrT \in \Br(\calG)$ an explicit finite set of primes outside which $\beta_\scrT$ is constant can be obtained in a similar way from \cite[Theorem 5.6]{Wilkinson}.
\end{remark}

\begin{proof}[Proof of Theorem~\ref{thm:221}]
By Lemma~\ref{lem:not35}, the map $\inv_p\beta_\scrT$ is constant whenever $p\not\in\{3,5\}$ and that the sum of these constants taken over these primes is $0$. It thus remains to determine the evaluation maps for $p\in\{3,5\}$.

In these two cases, we will show that, for $t\in\PP^1(\Q_p)-\scrS$, we have that $\inv_p\gamma_\scrT(t)=c+\frac{1}{2}$ implies $\inv_p\gamma_{\scrS-\scrT}(t)=c+\inv_p\left[\calG_\infty\right]$ where $c$ is the constant we wish to prove that evaluation of $\beta_\scrT$ obtains. To see that this is enough for our conclusion, suppose that $y\in\calG(\Q_p)$ is such that $t:=\pi(y)\not\in\scrS$. Arguing by contradiction, if $\inv_p\beta_\scrT(y)\neq c$, we have $\inv_p\gamma_\scrT(t)=c+\frac{1}{2}$ and so, by assumption, $\inv_p\gamma_{\scrS-\scrT}(t)=c+\left[\calG_\infty\right]$. Taking invariants of the relation $\gamma_\scrT(t)+\gamma_{\scrS-\scrT}(t)=\left[\calG_\infty\right]$ gives $\frac{1}{2}+\inv_p\left[\calG_\infty\right]=\inv_p\left[\calG_\infty\right]$, a contradiction. Therefore evaluation of $\beta_\scrT$ away from $\scrS$ is constant and takes on the value $c$ away from $\scrS$. We extend this result to all of $\calG(\Q_p)$ by analytic continuity.

The lemmas below show that the statement above holds for $p = 5$ with $c = 0$ and for $p = 3$ with $c = 1/2$. Thus the evaluation maps at $p \in \{3,5\}$ are constant and summing the invariants over all places gives $1/2$ and so $\calG(\A_\Q)^{\Br\calG}=\emptyset$, concluding the proof.
\end{proof}
\begin{lemma}
	If $t\in\PP^1(\Q_3)-\scrS$ is such that $\inv_3\gamma_\scrT(t)=0$ then $\inv_3\gamma_{\scrS-\scrT}(t)=0$.
\end{lemma}

\begin{proof}
The statement is immediate if $t=\infty$ since both algebras are normalized here. We therefore assume that $t$ is an affine point of the form $t=3^nu$ for some $3$-adic unit $u$. 

Observe that $\Q_3(\scrU)$ is the unramified quadratic extension of $\Q_3$, so 
\[
	\inv_3\Cor_{\Q_3\left(\scrU\right)/\Q_3}(7\theta_\scrU,t-\theta_\scrU)=\left(7\theta_\scrU,t-\theta_\scrU\right)_3.
\]
It is easily verified that $7\theta_\scrU$ is a non-square unit in the ring of integers of $\Q_3\left(\scrU\right)$.

If $n>0$, then $t^2+\frac{t}{2}-\frac{1}{4}\equiv\frac{-1}{4}\mod 3$ and so is a non-square unit in $\Z_3$. Therefore $\inv_3\gamma_\scrT(t)=\left(-3,-\frac{1}{4}\right)_3=\frac{1}{2}$. This contradicts our assumption, so we must have $n\leq 0$.

If $n=0$, then we note that the residue field of $\Q_3\left(\scrU\right)$ is a finite field with $9$ elements. Since $t\in\Q_3$, it belongs to the unique subfield of the residue field isomorphic to $\mathbb{F}_3$. On the other hand, since $\theta_\scrU\not\in\Q_3$, it does not belong to this subfield. Therefore $t\not\equiv\theta_\scrU\mod 3$ and so $t-\theta_\scrU$ is a unit in the ring of integers of $\Q_3(\scrU)$. Recalling that $7\theta_\scrU$ is a unit, we have $\inv_3\gamma_{\scrS-\scrT}(t)=\left(5,t\right)_3+\left(7\theta_\scrU,t-\theta_\scrU\right)_3=0$.

Finally, if $n<0$, then $\nu_3(t-\theta_\scrU)=\nu_3(t)=n$. Therefore, 
\begin{equation*}
\inv_3\gamma_{\scrS-\scrT}(t)=\left(5,t\right)_3+\left(7\theta_\scrU,t-\theta_\scrU\right)_3=\frac{n}{2}+\frac{n}{2}=0\,.
\end{equation*}
\end{proof}

\begin{lemma}
If $t\in\PP^1(\Q_5)-\scrS$ is such that $\inv_5\gamma_\scrT(t)=\frac{1}{2}$, then $\inv_5\gamma_{\scrS-\scrT}(t)=0$. 
\end{lemma}

\begin{proof}
Again, since both algebras are normalized at $t=\infty$, the result is immediate here and we may assume that $t=5^nu$ for some $5$-adic unit $u$.

We start by noting that $\Q_5\scrU)\simeq\Q_5\times\Q_5$, and under this ismorphism we have $\theta_\scrU\mapsto\left(x_1,x_2\right)$ with $x_1\equiv 3\mod 5$ and $x_2\equiv 10\mod 25$. Therefore 
$$\inv_5\Cor_{\Q_5\left(\scrU\right)/\Q_5}(7\theta_\scrU,t-\theta_\scrU)=\left(7x_1,t-x_1\right)_5+\left(7x_2,t-x_2\right)_5=\left(5,t-x_2\right)_5\,.$$

If $=n>0$, then $t^2+\frac{t}{2}-\frac{1}{4}\equiv-\frac{1}{4}\mod 5$ and so is a square in $\Z_5$. Therefore $\inv_5\gamma_\scrT(t)=0$, contradicting our assumption. We therefore have $n\leq 0$.

If $n\leq 0$, then, modulo squares, $t-x_2\equiv t$ and so $\left(5,t-x_2\right)_5=\left(5,t\right)_5$. It follows that 
\begin{equation*}
\inv_5\gamma_{\scrS-\scrT}(t)=\inv_5\Cor_{\Q_5\left(\scrU\right)/\Q_5}(7\theta_\scrU,t-\theta_\scrU)+\left(5,t\right)_5=2\left(5,t\right)_5=0\,.
\end{equation*}
\end{proof}

\begin{remark}
For the pencil considered in this section, $C'_\scrT=\Cor_{\kk(\scrT)/\Q}(\gamma_{\scrS-\scrT}(\scrT))$
ramifies precisely at $3$ and $7$. Over $k=\Q_3$, the class $C'_\scrT$ is therefore nonzero and
$\eps_\scrT=-3$ remains nonsquare in $\kk(\scrT_k) = k(\sqrt{5})$.
However, $\scrU$ remains irreducible over $k$, so the splitting hypothesis
of Proposition~\ref{prop3} fails, and so we cannot use it to conclude that the evaluation map is nonconstant. 

Since $\Cor_{\kk(\scrU)/\Q}(\gamma_\scrT(\scrU))$ ramifies precisely at $3$ and $41$, Proposition~\ref{prop1} shows that the value of $\gamma_\scrT$ does change under the involution $\iota = \iota_{\scrT,\scrU}$ on $\PP^1(k)$. But $\eps_\scrU$ does not have square norm over $k$ so we cannot relate the solubility of the fibers of $\calG$ above $t$ and $\iota(t)$ using Lemma~\ref{lem2}.
\end{remark}

\end{document}